\documentclass[11pt,a4paper]{amsart}
\usepackage[T1]{fontenc}
\usepackage{lmodern}
\usepackage{amsmath,amssymb,amsthm}
\usepackage[expansion=false]{microtype}
\usepackage[margin=25mm]{geometry}
\usepackage[hidelinks]{hyperref}

\newtheorem{theorem}{Theorem}[section]
\newtheorem{lemma}[theorem]{Lemma}
\theoremstyle{remark}
\newtheorem{remark}[theorem]{Remark}
\numberwithin{equation}{section}
\newcommand{\C}{\mathbb C}
\newcommand{\Sclass}{\mathcal S}

\DeclareMathOperator{\meas}{meas}
\DeclareMathOperator{\dist}{dist}

\begin{document}
	
\title[A qualitative criterion for joint universality]{A qualitative criterion for joint universality\newline in the Selberg class}
\date{}
\subjclass[2020]{11M41}
\keywords{joint universality, Selberg class, orthogonality}
	
\author{{\L}ukasz Pa\'nkowski}
\address{Faculty of Mathematics and Computer Science, Adam Mickiewicz University, Uniwersytetu Pozna\'nskiego 4, 61-614 Pozna\'{n}, Poland.}
\email{lpan@amu.edu.pl}

\thanks{The author was partially supported by the grant no. 2021/41/B/ST1/00241 from the National Science Centre, Poland.}

\begin{abstract}
We show that a qualitative form of Selberg-type orthogonality conditions for Dirichlet coefficients at primes suffices to establish joint universality of $L$-functions in the Selberg class, thereby strengthening the result of Lee, Nakamura and Pa\'nkowski.
\end{abstract}
\maketitle

\section{Introduction}

In 1977, Voronin \cite{Voronin} extended his remarkable universality theorem for the Riemann zeta function to families of Dirichlet $L$-functions associated with pairwise non-equivalent Dirichlet characters $\chi_1,\ldots,\chi_m$. Roughly speaking, he showed that the functions $L(s+i\tau,\chi_1),\ldots,L(s+i\tau,\chi_m)$ can simultaneously approximate arbitrary given non-vanishing analytic functions $f_j$, uniformly on suitable compact subsets of the strip $1/2<\Re s<1$, with the same $\tau$ for all $j$. Subsequent work has established joint universality for many other families of zeta- and $L$-functions arising in number theory. For an overview of these results, see Matsumoto's survey \cite[Section~4]{Matsumoto}. It is worth noting that many early proofs of joint universality relied on periodicity of the coefficients. Mishou \cite{Mishou} took a first step towards a criterion based on coefficient orthogonality by proving joint universality for
certain pairs of automorphic $L$-functions with real coefficients without assuming periodicity. Subsequently, Lee, Nakamura and Pa\'nkowski \cite{LNP} gave a criterion for arbitrary finite families in the Selberg class. Their criterion allows complex Dirichlet coefficients and assumes quantitative orthogonality relations of Selberg type.

In order to recall the main result of \cite{LNP}, we adopt the notation used there. An element of the Selberg class $\Sclass$ is given by an absolutely convergent Dirichlet series
$L(s)=\sum_{n\ge1}a_L(n)n^{-s}$ for $\Re s>1$. It has an Euler product, admits meromorphic continuation to $\C$ with at most a pole at $s=1$, and satisfies a functional equation of Riemann type and the Ramanujan conjecture $a_L(n)\ll_\varepsilon n^\varepsilon$ for every $\varepsilon>0$. We refer to \cite{KaczorowskiPerelli} for the precise definition of the Selberg class. Moreover, we write $\sigma_{\mathrm m}(L)$ for the abscissa of the mean-square half-plane for $L$.

Let $L_1,\ldots,L_m\in\Sclass$ and put $\sigma_L=\max_{1\le j\le m}\sigma_{\mathrm m}(L_j)$. Then \cite[Theorem~1.2]{LNP} states that the functions $L_1,\ldots,L_m$ are jointly universal in the strip $\sigma_L<\Re s<1$ if, for suitable constants, the following relations hold for $1\le k\le m$,
\begin{equation}\label{eq:SOC1}
 \sum_{p\le x}|a_{L_k}(p)|^2
 =\sum_{\nu=1}^{2m+1}\frac{c_\nu^{(k)}x}{(\log x)^\nu}
  +O\left(\frac{x}{(\log x)^{2m+2}}\right),
 \qquad c_1^{(k)}>0,
\end{equation}
and, for $1\le k\ne l\le m$,
\begin{equation}\label{eq:SOC2}
 \sum_{p\le x}a_{L_k}(p)\overline{a_{L_l}(p)}
 =\sum_{\nu=2}^{2m+1}\frac{c_\nu^{(k,l)}x}{(\log x)^\nu}
  +O\left(\frac{x}{(\log x)^{2m+2}}\right).
\end{equation}
Notice that in \eqref{eq:SOC1} and \eqref{eq:SOC2} both the number of summands in the main terms and the upper bounds for the error terms depend on $m$, the number of $L$-functions for which we want to prove joint universality. The aim of the paper is to remove this rather unnatural dependence by proving joint universality under the following substantially weaker, qualitative
orthogonality condition: 
\begin{equation}\label{eq:orthogonality}
 \sum_{p\le x}a_{L_k}(p)\overline{a_{L_l}(p)}
 =\delta_{kl}\kappa_k\pi(x)+o(\pi(x)),
 \qquad 1\le k,l\le m
\end{equation}
for some $\kappa_1,\ldots,\kappa_m>0$, where $\pi(x)$ counts the primes not exceeding $x$ and $\delta_{kl}$ denotes the Kronecker delta.

\begin{theorem}\label{thm:main}
Let $L_1,\ldots,L_m\in\Sclass$ satisfy \eqref{eq:orthogonality}. For each $1\le j\le m$, let $K_j$ be a compact subset of $\{s\in\C:\sigma_L<\Re s<1\}$ with connected complement, and let
$f_j$ be continuous and non-vanishing on $K_j$ and analytic in its interior. Then, for every $\varepsilon>0$,
\[
 \liminf_{T\to\infty}\frac1T\meas\left\{
 \tau\in[0,T]:
 \max_{1\le j\le m}\max_{s\in K_j}
 |L_j(s+i\tau)-f_j(s)|<\varepsilon
 \right\}>0.
\]
\end{theorem}
For $m=1$, the qualitative condition \eqref{eq:orthogonality} was already used by Nagoshi and Steuding \cite{NagoshiSteuding} to establish universality for $L$-functions in the Selberg class.

To expect joint universality for a finite family of $L$-functions, we need some form of independence among them. Selberg's conjecture seems to be the most natural assumption of this kind in the Selberg class. For pairwise distinct primitive $L$-functions, it predicts
\[
\sum_{p\le x}\frac{a_{L_k}(p)\overline{a_{L_l}(p)}}{p}
=\delta_{kl}\log\log x+R_{kl}(x),\qquad R_{kl}(x)=O(1).
\]
As observed by Nakamura \cite[Example~7.4 and Remark~7.5]{Nakamura}, the functions $L_1(s)=L(s,\chi)$ and $L_2(s)=L(s-i,\chi)$, with $\chi$ a primitive non-principal Dirichlet character modulo $q$, satisfy the above formula but cannot be jointly universal. In fact, the prime number theorem and partial summation give
\[
R_{21}(x)=\overline{R_{12}(x)}
=\sum_{\substack{p\le x\\p\nmid q}}p^{i-1}
=c_{21}+\frac{x^i}{i\log x}
+O\!\left(\frac{1}{(\log x)^2}\right)
\]
and $R_{kk}(x)=c_{kk}+O((\log x)^{-2})$ for $k=1,2$. Hence even the stronger form of Selberg's conjecture with $R_{kl}(x)=c_{kl}+O(1/\log x)$ for all $k,l$ is insufficient for joint universality.

Thus our hypothesis \eqref{eq:orthogonality} is nearly optimal in the sense that it already follows by partial summation (with $\kappa_k=1$ for all $k$) from the slightly stronger form of Selberg's
conjecture in which
\begin{equation*}
	R_{kl}(x)=c_{kl}+\frac{c'_{kl}}{\log x}+o\left(\frac{1}{\log x}\right)
	\qquad (1\le k,l\le m).
\end{equation*}

For brevity, we shall focus on the proof of the denseness
lemma under the weaker hypothesis \eqref{eq:orthogonality},
since the remaining steps in the proof of
Theorem~\ref{thm:main} are essentially the same as
in \cite{LNP}.

In \cite[Corollary~2.7]{LNP}, Markov's inequality is
applied successively to the polynomials approximating
the Laplace transforms $\Delta_j$ defined in
\eqref{eq:Delta} in order to find
a common interval on which the modulus of each transform
is bounded below by a constant multiple of its modulus
at a suitably chosen point, up to an exponentially small
error. Starting from $[x,x+1]$, this procedure yields
a sequence of nested intervals of lengths
$\asymp x^{-2j}$, $1\le j\le m$.
The length of the resulting interval accounts for the
dependence of the required order of the error terms
in \eqref{eq:SOC1} and \eqref{eq:SOC2} on the number $m$
of $L$-functions.

Our key observation is that, rather than obtaining
individual lower bounds for all the transforms, it
suffices to find an interval on which the modulus of
one of the transforms is bounded below by $M>0$,
while all the transforms are uniformly $O(M)$
on that interval and have total variation $O(M)$.
This observation alone makes the required order of
the error terms independent of $m$, even when using
Markov's inequality (see Remark~\ref{rmk:Markov}). However, the resulting orthogonality
conditions are still quantitative. By introducing a
common Gaussian weight and applying Bernstein's
inequality instead of Markov's inequality, we obtain
an interval of fixed positive length, so that qualitative
orthogonality conditions suffice.

\section{Proof of the main theorem}

Choose $\sigma_L<\sigma_1<\sigma_2<1$ and $R>0$ so that
$K_1,\ldots,K_m\subset D_R$, where
\[
D=\{s\in\C:\sigma_1<\Re s<\sigma_2\},\qquad
D_R=\{s\in D:|\Im s|<R\}.
\]
Write $H(G)$ for the space of holomorphic functions on $G$ with the topology of uniform convergence on compact subsets. Let $\omega(p)$, indexed by the primes, be independent random variables uniformly distributed on the unit circle, and extend $\omega$ completely multiplicatively to $\mathbb N$. Using the same $\omega$ for all $j$, we define $L_j(s,\omega)$ by
 the following Dirichlet series and Euler product, both of which converge locally uniformly on $D$ for almost every $\omega$,  
\[
L_j(s,\omega)
=\sum_{n\ge1}\frac{a_{L_j}(n)\omega(n)}{n^s}
=\prod_p\left(1+\sum_{\nu\ge1}
\frac{a_{L_j}(p^\nu)\omega(p)^\nu}{p^{\nu s}}\right).
\]
For Borel sets $A\subset H(D_R)^m$, put
\[
\begin{aligned}
	P_T(A)&=\frac1T\meas\{\tau\in[0,T]:
	(L_j(s+i\tau))_{j=1}^m\in A\},\\
	P(A)&=\mathbb P\{(L_j(s,\omega))_{j=1}^m\in A\}.
\end{aligned}
\]
By Steuding's joint limit theorem \cite[Theorem~12.1]{Steuding}, in the form given in \cite[Theorem~3.1 and Corollary~3.2]{LNP} for the Selberg class, $P_T$ converges weakly to $P$ as $T\to\infty$. Hence, as in the proof of \cite[Theorem~12.5]{Steuding}, to complete the proof it suffices to show that the support of the measure $P$ is $S(D_R)^m$, where
\[
S(D_R)=\{f\in H(D_R): f\equiv0
\text{ or }f(s)\ne0\text{ for every }s\in D_R\}.
\]

Let $U$ be any bounded simply connected domain with smooth Jordan boundary and $\overline U\subset D$. Let $H_1$ be the closure of $H(D)|_U$ in $L^2(U)$. By the arguments in the proofs of \cite[Proposition~2.1 and Lemma~3.3]{LNP} (see also \cite[Lemmas~12.6 and~12.7]{Steuding}), the support identity follows if, for every $y>0$, the sums of convergent series of the form
\[
\sum_{p>y}z_p h_p(s),\qquad
h_p(s)=p^{-s}\bigl(a_{L_1}(p),\ldots,a_{L_m}(p)\bigr),
\qquad |z_p|=1,
\]
are dense in $H_1^m$.

We apply the criterion in \cite[Lemma~2.2]{LNP} (see also \cite[Theorem~5.4]{Steuding}). Since \eqref{eq:orthogonality} implies $\sum_p|a_{L_j}(p)|^2/p=\infty$ for every $j$, we have $\sigma_{\mathrm m}(L_j)\ge1/2$ and hence $\sigma_1>1/2$. Therefore, the first condition in the criterion follows from the Ramanujan conjecture, since for $0<\varepsilon<\sigma_1-1/2$ we have
\[
\sum_p\|h_p\|_{H_1^m}^2
\ll_\varepsilon \sum_p p^{-2\sigma_1+2\varepsilon}<\infty.
\]
For the second condition it suffices to prove that, for every nonzero $\boldsymbol g=(g_1,\ldots,g_m)\in H_1^m$,
\[
\sum_p|\langle h_p,\boldsymbol g\rangle_{H_1^m}|
=\sum_p\left|\sum_{j=1}^m a_{L_j}(p)
\iint_U p^{-s}\overline{g_j(s)}\,dA(s)\right|=\infty.
\]
This is precisely the assertion of the following lemma.

\begin{lemma}\label{lem:density}
Assume \eqref{eq:orthogonality}. For every nonzero vector $\boldsymbol g=(g_1,\ldots,g_m)\in H_1^m$, put
\begin{equation}\label{eq:Delta}
 \Delta_j(z)=\iint_U e^{-sz}\overline{g_j(s)}\,dA(s).
\end{equation}
Then
\begin{equation}\label{eq:divergence}
 \sum_p\left|\sum_{j=1}^m
 a_{L_j}(p)\Delta_j(\log p)\right|=\infty.
\end{equation}
\end{lemma}

\begin{proof}
Since $\boldsymbol g\ne0$, we may assume without loss of generality that $g_1\ne0$.

Repeating the argument in the proof of \cite[Lemma~2.3]{LNP}, which relies on the Phragm\'en--Lindel\"of theorem and the density of polynomials in the Bergman space $H_1$, we obtain a sequence $x_k\to\infty$ such that
\begin{equation}\label{eq:lower}
|\Delta_1(x_k)|	\gg e^{-\sigma_2x_k}.
\end{equation}
Moreover, directly from \eqref{eq:Delta} we get
\begin{equation}\label{eq:upper}
|\Delta_j(t)|\ll e^{-\sigma_1t}
 \qquad(t\ge0, \quad j=1,2,\ldots,m).
\end{equation}
Fix $\eta,\epsilon\in(0,1)$ so small that
\begin{equation}\label{eq:positive-exponent}
	(1-\epsilon)(1-\eta)>\sigma_2.
\end{equation}
For each $k$, put $x=x_k$.

To prove \eqref{eq:divergence}, as in the proof of
\cite[Lemma~2.3]{LNP}, we seek a lower bound for
the second moment
\[
\sum_{\log p\in J}
\left|\sum_{j=1}^m a_{L_j}(p)\Delta_j(\log p)\right|^2
\]
on a suitable interval $J$. Under the qualitative
condition \eqref{eq:orthogonality}, the main term in
\[
\sum_{e^u<p\le e^v}|a_{L_j}(p)|^2
=\kappa_j\bigl(\pi(e^v)-\pi(e^u)\bigr)
+o(\pi(e^v))
\]
may be dominated by the error term if $v-u\to0$.
We therefore seek an interval $J$ of fixed positive
length $h$, for which
$\pi(e^{u+h})-\pi(e^u)\sim(e^h-1)\pi(e^u)$.


To find such an interval $J$, we begin with the longer interval \(I=[a,b]=[(1-\eta)x,(1+\eta)x]\). Since $x\in I$, \eqref{eq:lower} gives
\[
\max_{t\in I}|\Delta_1(t)|\ge|\Delta_1(x)|\gg e^{-\sigma_2x}.
\]
Unlike in \cite[Corollary~2.7]{LNP}, we do not need
individual lower bounds for all the transforms
$\Delta_j$. Indeed, a lower bound for just one
diagonal contribution suffices, while partial
summation requires only upper bounds for the size
and variation of the products
$\Delta_j\overline{\Delta_k}$.
We therefore seek a subinterval $J\subset I$ of
fixed positive length on which all $|\Delta_j|$
and $|\Delta_j'|$ admit a common upper bound,
while for some $j_0$, $|\Delta_{j_0}(t)|$ remains
comparable to this bound throughout $J$ and
satisfies $|\Delta_{j_0}(t)|\gg e^{-\sigma_2x}$. In the proof of \cite[Lemma~2.6]{LNP}, truncating
the exponential series under the integral gives
a polynomial in $t$ of degree $O(x)$, whose
derivative is then estimated by Markov's inequality. However, on our longer interval $I$, we use Bernstein's inequality (see \cite[Chapter~4, \S~1, Corollary~1.2]{DeVoreLorentz}), which, after rescaling to $[a,b]$, gives
\begin{equation}\label{eq:Bernestein}
	|P'(t)|\le
\frac{n}{\sqrt{(t-a)(b-t)}}\max_{u\in[a,b]}|P(u)|
\qquad(a<t<b)
\end{equation}
for every complex polynomial $P$ of degree at most $n$. Notice that for $|t-x|\le\eta x/2$, the factor on the right is at most $2n/(\eta x)$ and is therefore bounded uniformly in $x$ for $n=O(x)$, which is crucial for the argument below.

The largest value of $|\Delta_j(t)|$ over $1\le j\le m$ and $t\in I$ may, however, occur at an endpoint. We therefore choose a Gaussian weight $W_x$ in the following way
\[
W_x(t)=e^{-q_x(t)},\qquad q_x(t)=\frac{4(t-x)^2}{\eta^2x},
\]
so that, for sufficiently large $x$, the function $t\mapsto\max_{1\le j\le m}|W_x(t)\Delta_j(t)|$ attains its maximum on $I$ in the middle half of $I$. Then we shall consider 
\[
Q_j(t)=W_x(t)\Delta_j(t) = \iint_U e^{-st-q_x(t)}\overline{g_j(s)}\,dA(s),\qquad 1\le j\le m,
\]
instead of $\Delta_j(t)$ and follow the idea of the proof of \cite[Lemma 2.6]{LNP} with the use of Bernstein's inequality.

Choose $t_0\in I$, $j_0\in\{1,\ldots,m\}$ and $M\ge0$ such that
\[
M:=|Q_{j_0}(t_0)|
=\max_{1\le j\le m}\max_{t\in I}|Q_j(t)|.
\]
Since $W_x(x)=1$, we have
\begin{equation}\label{eq:M-lower}
	M\ge |Q_1(x)|=|\Delta_1(x)|\gg e^{-\sigma_2x}.
\end{equation}
If $t\in I$ and $|t-x|\ge\eta x/2$, we have $W_x(t)\le e^{-x}$. By \eqref{eq:upper}, we obtain uniformly for such $t$
\[
\max_{1\le j\le m}|Q_j(t)|\ll e^{-x}=o(M).
\]
Hence, for all sufficiently large $k$,
\begin{equation}\label{eq:interior}
	|t_0-x|<\frac{\eta x}{2},\qquad \dist(t_0,\{a,b\})\ge\frac{\eta x}{2}.
\end{equation}

Fix $A>\sigma_2$ and
\[
 r\ge\max\left(1,\max_{s\in\overline U}|s|\right), \qquad B=2r+4,\qquad K=\lfloor c_0x\rfloor,
\]
where $c_0>0$ is sufficiently large that $c_0\log(c_0/(eB))>A+B+1$. For $t\in I$ we have
\[
 |st+q_x(t)|\le Bx,
 \qquad |s+q_x'(t)|\le r+8/\eta.
\]
Define
\[
 R_j(t)=\iint_U
 \left(\sum_{\ell=0}^{K}
       \frac{(-st-q_x(t))^\ell}{\ell!}\right)
 \overline{g_j(s)}\,dA(s).
\]
Each $R_j$ has degree at most $2K$ in $t$. Since $(K+1)!\geq ((K+1)/e)^{K+1}$, we obtain
\[
 \begin{aligned}
e^{-(st+q_x(t))}-\sum_{\ell=0}^{K}\frac{(-(st+q_x(t)))^\ell}{\ell!}
 &=O\left(\sum_{\ell=0}^{\infty}
       \frac{(Bx)^{K+1+\ell}}{(K+1+\ell)!}\right)\\
 &=O\left(\frac{(Bx)^{K+1}}{(K+1)!}
       \sum_{\ell=0}^{\infty}\frac{(Bx)^\ell}{\ell!}\right)\\
 &=O\left(e^{Bx}\exp\left(-(K+1)\log\left(\frac{K+1}{eBx}\right)\right)\right)\\
&=O\left(e^{Bx}\exp\left(-c_0x\log\left(\frac{c_0}{eB}\right)\right)\right)\\
&=O\left( e^{-Ax}\right).
 \end{aligned}
\]
Moreover, since \(\frac{K+1}{Bx}\ll 1\), we have
\begin{align*}
\frac{d}{dt}e^{-(st+q_x(t))}
	+(s+q_x'(t))\sum_{\ell=0}^{K-1}
	\frac{(-st-q_x(t))^\ell}{\ell!} 
	&=O\left(\frac{(Bx)^K}{K!}
	\sum_{\ell=0}^{\infty}\frac{(Bx)^\ell}{\ell!}\right) 
	=O\left( e^{-Ax}\right).
\end{align*}
Uniformly for $t\in I$ and $1\le j\le m$, we have
\begin{equation}\label{eq:approximation}
	Q_j(t)=R_j(t)+O(e^{-Ax}),\qquad
	Q_j'(t)=R_j'(t)+O(e^{-Ax}).
\end{equation}
By the definition of $M$,
\[
\max_{1\le j\le m}\max_{u\in I}|R_j(u)|
\le M+O(e^{-Ax})\ll M,
\]
since $A>\sigma_2$ and \eqref{eq:M-lower} gives $e^{-Ax}=o(M)$.

By \eqref{eq:interior}, if $|t-t_0|\le1$, then $\sqrt{(t-a)(b-t)}\ge\eta x/4$ for all sufficiently large $x$. Since $\deg R_j\leq 2c_0x$, applying \eqref{eq:Bernestein} gives, for every $j=1,2,\ldots,m$ and $|t-t_0|\leq 1$,
\[
|R_j'(t)|
\le \frac{8c_0}{\eta}\max_{u\in I}|R_j(u)|
\ll M.
\]
Hence, by \eqref{eq:approximation}, for every $j=1,2,\ldots,m$ and $|t-t_0|\leq 1$,
\begin{equation}\label{eq:derivative}
	|Q_j'(t)|\le C_0M,
\end{equation}
where $C_0>0$ is independent of $j$ and $x$.

Fix $h\in(0,1]$ such that $C_0h\le \tfrac12$ and put $J=[t_0,t_0+h]$. By \eqref{eq:interior}, $J\subset I$ for all sufficiently large $x$. By \eqref{eq:derivative} and the choice of $h$, for every $t\in J$ we have
\begin{equation}\label{eq:freezing}
|Q_{j_0}(t)|\ge |Q_{j_0}(t_0)|-C_0M(t-t_0)\ge M/2.
\end{equation}
Since $|q_x(t)-q_x(t_0)|\le 8h/\eta$ for $t\in J$, we have $W_x(t)\asymp_\eta W_x(t_0)$ on $J$. Moreover, since $\Delta_j'(t)=W_x^{-1}(t)(Q_j'(t)+q_x'(t)Q_j(t))$, it follows from \eqref{eq:derivative} and \eqref{eq:freezing} that for $t\in J$
\begin{equation}\label{eq:estimateDelta}
\max\bigl\{|\Delta_j(t)|,|\Delta_j'(t)|\bigr\}
\ll \frac{M}{W_x(t_0)}
\quad (1\le j\le m),
\qquad
|\Delta_{j_0}(t)|\gg \frac{M}{W_x(t_0)}.
\end{equation}

Now, let ${\sum_p}^*$ denote the sum over primes $p\in \Big(e^{t_0}, e^{t_0+h}\Big]$. Then for these $p$ we have $\log p\in J$.

Since $h$ is fixed, by \eqref{eq:orthogonality} we have, uniformly for $u\in J$,
\begin{equation}\label{eq:deltaKronecker}
	\sum_{e^{t_0}< p\le e^u}
\bigl(a_{L_j}(p)\overline{a_{L_k}(p)}-\delta_{jk}\kappa_j\bigr)
=o\!\left(\frac{e^{t_0}}{t_0}\right).
\end{equation}
Using partial summation, \eqref{eq:estimateDelta} and the prime number theorem, we obtain
\begin{equation}\label{eq:second-moment}
	\begin{aligned}
		{\sum_p}^*\left|\sum_{j=1}^m a_{L_j}(p)\Delta_j(\log p)\right|^2&=\sum_{j=1}^m\kappa_j{\sum_p}^*|\Delta_j(\log p)|^2
		+o\!\left(\frac{M^2}{W_x(t_0)^2}\frac{e^{t_0}}{t_0}\right)\gg \frac{M^2}{W_x(t_0)^2}\frac{e^{t_0}}{t_0}.
	\end{aligned}
\end{equation}

From the definition of the Selberg class, we have $a_{L_j}(p)\ll_\epsilon p^\epsilon$, and hence
\[
\left|\sum_{j=1}^m a_{L_j}(p)\Delta_j(\log p)\right|
\ll_\epsilon \frac{Me^{\epsilon t_0}}{W_x(t_0)}.
\]
Hence, since $W_x(t_0)\leq 1$, \eqref{eq:positive-exponent} and \eqref{eq:M-lower} give 
\[
\sum_p^*\left|\sum_{j=1}^m a_{L_j}(p)\Delta_j(\log p)\right|
\gg \frac{M}{W_x(t_0)}\frac{e^{(1-\epsilon)t_0}}{t_0}
\gg
\frac{\exp\{[(1-\epsilon)(1-\eta)-\sigma_2]x\}}{x}
\longrightarrow\infty,
\]
which completes the proof.
\end{proof}

\begin{remark}\label{rmk:Markov}
The advantage of using a common upper bound for
all the transforms $\Delta_j$ can already be seen
without the Gaussian weight or Bernstein's inequality.
In contrast to the successive applications of Markov's
inequality in \cite[Corollary~2.7]{LNP}, which lead
to an interval of length $\asymp x^{-2m}$, we need
to restrict the initial interval only once.

Indeed, taking $I=[x,x+1]$, as in \cite{LNP}, put
\[
M_0=\max_{1\le j\le m}\max_{t\in I}|\Delta_j(t)|.
\]
Using the polynomial approximation above with $q_x=0$
and applying Markov's inequality
\cite[Corollary~2.5]{LNP} on $I$, we obtain
\[
|\Delta_j'(t)|\ll x^2M_0
\qquad (t\in I,\ 1\le j\le m),
\]
since $K^2/|I|\asymp x^2$ and, by \eqref{eq:lower},
$M_0\gg e^{-\sigma_2x}$.
Consequently, there exist an index $j_0$ and a
subinterval $J=[a,a+h]\subset I$ of length $h=c/x^2$,
with a sufficiently small fixed $c>0$, such that
\[
|\Delta_{j_0}(t)|\ge M_0/2
\qquad (t\in J).
\]
This suffices to bound the diagonal main term from below.
Moreover, using the above derivative estimate and the fact
that $h=c/x^2$, partial summation shows that the off-diagonal
terms, as well as the error terms in the diagonal
contributions, are
\[
o\left(M_0^2\frac{\pi(X)}{(\log X)^2}\right),
\qquad X=e^a,
\]
provided that
\[
\sum_{p\le X}a_{L_j}(p)\overline{a_{L_k}(p)}
=\delta_{jk}\kappa_j\pi(X)
+o\left(\frac{\pi(X)}{(\log X)^2}\right)
\]
for $1\le j,k\le m$.
The required order of the error terms thus reflects
the length of $J$. Since
$\pi(Xe^h)-\pi(X)\asymp\pi(X)/(\log X)^2$,
the diagonal main term is
$\gg M_0^2\pi(X)/(\log X)^2$.
Hence the above orthogonality conditions already suffice
to establish joint universality using Markov's inequality
alone.

Thus, even with the initial interval and Markov's
inequality used in \cite{LNP}, the required order of
the error terms can be made independent of $m$.
By taking an initial interval of length $\asymp x$,
introducing a common Gaussian weight and applying
Bernstein's inequality instead of Markov's inequality,
we are able to increase the length of $J$ from
$\asymp x^{-2}$ to a fixed positive constant and hence
to replace the quantitative orthogonality conditions
by the qualitative condition \eqref{eq:orthogonality}.
\end{remark}

\begin{remark}\label{rem:gram}
Theorem~\ref{thm:main} remains valid if \eqref{eq:orthogonality} is replaced by
\begin{equation}\label{eq:gram}
 \lim_{x\to\infty}\frac{1}{\pi(x)} \sum_{p\le x}a_{L_j}(p)\overline{a_{L_k}(p)}=C_{jk} \quad(1\le j,k\le m),
\end{equation}
where $C=(C_{jk})_{1\le j,k\le m}$ is a positive definite Hermitian matrix. In particular, we have $\lambda_{\min}(C)>0$, where $\lambda_{\min}(C)$ denotes the smallest eigenvalue of $C$. 

Indeed, in the proof of Lemma~\ref{lem:density}, put $C_{jk}$ in place of $\delta_{jk}\kappa_j$  in \eqref{eq:deltaKronecker}. Partial summation using \eqref{eq:estimateDelta} gives the same error
bound as in \eqref{eq:second-moment}. Regard $v_p=\bigl(\overline{\Delta_j(\log p)}\bigr)_{j=1}^m$ as a column vector. Since $v^*Cv\ge\lambda_{\min}(C)\|v\|_2^2$ for every $v\in\C^m$,
the main term satisfies
\[
\begin{aligned}
	{\sum_p}^*\sum_{j,k=1}^m
	C_{jk}\Delta_j(\log p)\overline{\Delta_k(\log p)}
	&={\sum_p}^*v_p^*Cv_p\ge \lambda_{\min}(C){\sum_p}^*\sum_{j=1}^m|\Delta_j(\log p)|^2.
\end{aligned}
\]
Thus the rest of the proof proceeds as before.

As a first example of an application of Theorem \ref{thm:main} with \eqref{eq:gram}, consider $L_1,\ldots,L_m\in\Sclass$ whose coefficients at primes can be written as
\[
a_{L_j}(p)=\sum_{\ell=1}^r b_{j\ell}\chi_\ell(p)
\qquad (1\le j\le m)
\]
for all but finitely many primes $p$, where $\chi_1,\ldots,\chi_r$ are pairwise non-equivalent Dirichlet characters and $b_{j\ell}\in\C$. The prime number theorem in arithmetic progressions and the
orthogonality of Dirichlet characters give
\[
\lim_{x\to\infty}\frac{1}{\pi(x)}
\sum_{p\le x}a_{L_j}(p)\overline{a_{L_k}(p)}
=\sum_{\ell=1}^r b_{j\ell}\overline{b_{k\ell}}.
\]
Thus the matrix in \eqref{eq:gram} is $C=BB^*$, where $B=(b_{j\ell})$. It is positive definite precisely when $B$ has rank $m$. Hence Theorem~\ref{thm:main} applies whenever the rows
of $B$ are linearly independent, whereas \eqref{eq:orthogonality} requires them to be nonzero and pairwise orthogonal.

In particular, consider the products
\[
L_j(s)=\prod_{\ell=1}^r L(s,\chi_\ell)^{n_{j\ell}}
\qquad (1\le j\le m),
\]
where $\chi_1,\ldots,\chi_r$ are pairwise distinct primitive Dirichlet characters and the $n_{j\ell}$ are nonnegative integers. Since $a_{L_j}(p)=\sum_{\ell=1}^r n_{j\ell}\chi_\ell(p)$, the matrix $B$  is simply $(n_{j\ell})_{1\leq \ell\leq r}^{1\leq j\leq m}$. Thus it suffices that
this matrix have rank $m$. Whenever two of the products share a factor $L(s,\chi_\ell)$, the corresponding off-diagonal entry of $C$ is positive and \eqref{eq:orthogonality} fails.

As a second example, consider the Riemann zeta-function $\zeta(s)$ and the Dedekind zeta-function $\zeta_K(s)$ associated with an arbitrary number field $K$ of degree $d=[K:\mathbb Q]\geq 2$. Write $K=\mathbb Q(\theta)$, where $\theta$ is an algebraic integer with minimal polynomial $f$. Let $X$ be the set of roots of $f$ and $G$ the Galois group of its splitting field over $\mathbb Q$.

By \cite[\S~13.1, (13.2)--(13.3)]{Steuding}, for $p\nmid\operatorname{disc}(f)$ we have
\[
a_{\zeta_K}(p)
=\#\{\mathfrak p\subset\mathcal O_K:\mathrm N\mathfrak p=p\}
=\#\{u\in\mathbb F_p:f(u)=0\}.
\]
Hence, by the Chebotarev density theorem (see \cite[Theorem~3.6 and Proposition~3.10]{SerreLectures}), for every positive integer $r$,
\[
M_r:=\lim_{x\to\infty}\frac{1}{\pi(x)}
\sum_{p\leq x}a_{\zeta_K}(p)^r
=\frac{1}{|G|}\sum_{\sigma\in G}
\bigl(\#\{u\in X:\sigma(u)=u\}\bigr)^r.
\]
Since $f$ is irreducible over $\mathbb Q$, there is exactly one orbit of $G$ on $X$. Hence Burnside's lemma (see the proof of \cite[Proposition~3.10]{SerreLectures}) gives $M_1=1$. Moreover, since for $\sigma=\operatorname{id}$ we have $\#\{u\in X:\sigma(u)=u\}=d$, 
\[
M_2-1 = M_2-2M_1+1=\frac{1}{|G|}\sum_{\sigma\in G} \bigl(\#\{u\in X:\sigma(u)=u\}-1\bigr)^2 \geq\frac{(d-1)^2}{|G|}>0.
\]
Thus, since $a_\zeta(p)=1$, condition \eqref{eq:orthogonality} fails, whereas \eqref{eq:gram} holds with the positive definite matrix
\[
C=\begin{pmatrix}
	1&1\\
	1&M_2
\end{pmatrix}.
\]
Since $\zeta$ and $\zeta_K$ belong to the Selberg class and have degrees $1$ and $d$, respectively, \cite[Corollary~6.11]{Steuding} gives $\max\{\sigma_{\mathrm m}(\zeta), \sigma_{\mathrm m}(\zeta_K)\} \leq 1-1/d$. Consequently, $\zeta$ and $\zeta_K$ are jointly universal in the strip $1-1/d<\Re s<1$. Note that the joint universality of $\zeta$ and $\zeta_K$ also follows from \cite[Theorem~13.6]{Steuding}, but in the strip $1-1/|G|<\Re s<1$. Our result therefore gives a wider strip whenever $K/\mathbb Q$ is not Galois.

Finally, let us note that the quotient $L_K(s):=\zeta_K(s)/\zeta(s)$ is an Artin $L$-function (see \cite[\S\S~13.6--13.7]{Steuding}). Since $a_{L_K}(p)=a_{\zeta_K}(p)-1$, the relations $M_1=1$ and $M_2>1$ imply that $\zeta$ and $L_K$ satisfy \eqref{eq:orthogonality}. However, the application of Theorem~\ref{thm:main} to this pair would require $L_K\in\mathcal S$, which would follow from Dedekind's conjecture (and hence from Artin's conjecture).
Our approach avoids this requirement by applying \eqref{eq:gram} directly to $\zeta$ and $\zeta_K$. See also the conditional approach in \cite[\S~4]{LNP}.
\end{remark}


\begin{thebibliography}{99}
	
\bibitem{DeVoreLorentz} R.~A.~DeVore and G.~G.~Lorentz, \emph{Constructive Approximation}, Grundlehren der mathematischen Wissenschaften, vol.~303, Springer-Verlag, Berlin, 1993.

\bibitem{KaczorowskiPerelli} J. Kaczorowski, A. Perelli, \textit{The Selberg class: a survey}, in: K. Gy\"ory, H. Iwaniec, J. Urbanowicz (ed.), Number Theory in Progress: Proceedings of the International Conference on Number Theory organized by the Stefan Banach International Mathematical Center in Honor of the 60th Birthday of Andrzej Schinzel, Zakopane, Poland, June 30-July 9, 1997; Berlin, Boston: De Gruyter, 1999, 953--992.

\bibitem{LNP} Y.~Lee, T.~Nakamura and \L.~Pa\'nkowski, \emph{Selberg's orthonormality conjecture and joint universality of $L$-functions}, Math. Z. \textbf{286} (2017), 1--18. 

\bibitem{Matsumoto} K.~Matsumoto, \emph{A survey on the theory of universality for zeta and $L$-functions}, in \emph{Number Theory: Plowing and Starring Through High Wave Forms},
World Scientific, 2015, 95--144.

\bibitem{Mishou} H.~Mishou, \emph{Joint universality theorems for pairs of automorphic zeta functions}, Math. Z. \textbf{277} (2014), 1113--1154.

\bibitem{NagoshiSteuding} H.~Nagoshi and J.~Steuding, \emph{Universality for $L$-functions in the Selberg class}, Lith. Math. J. \textbf{50} (2010), 293--311.

\bibitem{Nakamura} T.~Nakamura, \emph{Joint value approximation and joint universality for several types of zeta functions}, Acta Arith. \textbf{134} (2008), 67--82. 

\bibitem{SerreLectures} J.-P.~Serre, \emph{Lectures on $N_X(p)$}, Research Notes in Mathematics, vol.~11, Chapman \& Hall/CRC, 2012.

\bibitem{Steuding} J.~Steuding, \emph{Value-Distribution of $L$-Functions}, Lecture Notes in Math., vol.~1877, Springer, Berlin, 2007.

\bibitem{Voronin} S.~M.~Voronin, \emph{Analytic properties of Dirichlet generating functions of arithmetic objects}, doctoral thesis, Steklov Mathematical Institute, Moscow, 1977 (in Russian).

\end{thebibliography}
\end{document}